\documentclass[11pt,reqno]{amsart}
\usepackage{amsfonts,amssymb,amsmath,amsthm,adjustbox}
\usepackage[margin=1.25in]{geometry}
\usepackage[hidelinks]{hyperref}
\usepackage{enumerate}
\usepackage{microtype}
\usepackage{mathtools}
\usepackage{cite}
\usepackage{color}
\usepackage{tikz-cd}
\usepackage{float}
\usepackage[foot]{amsaddr}
\usepackage{orcidlink}

\theoremstyle{plain}
\newtheorem{theorem}{Theorem}
\newtheorem{corollary}[theorem]{Corollary}
\newtheorem{lemma}[theorem]{Lemma}

\newtheorem{proposition}[theorem]{Proposition}
\theoremstyle{definition}

\title[Simultaneous jumps of the totient and sum-of-divisors functions]{Simultaneous jumps of the totient and sum-of-divisors functions at squarefree integers}

\author{Owen Blume}
\address{Owen Blume, University of Delaware, Newark, DE}

\author{Jacob Mayle}
\address{Jacob Mayle, University of Delaware, Newark, DE}

\subjclass[2020]{Primary 11A25; Secondary 11A41, 11D72}

\date{\today}

\begin{document}

\begin{abstract}
We study the simultaneous equations $\varphi(n+h)=\varphi(n)+h$ and $\sigma(n+h)=\sigma(n)+h$ for squarefree composite integers $n$ and $n+h$, where $h$ is a positive integer and $\varphi$ and $\sigma$ denote Euler's totient function and the sum-of-divisors function, respectively. When $8\nmid h$, we characterize all solutions in terms of four primes and show that the smallest such value of $h$ is $12$. In particular, our characterization resolves the squarefree case of a conjecture of McCranie. We also characterize, in terms of six primes, all solutions for which both $n$ and $n+h$ have exactly three prime factors and show that $32\mid h$ and $h\geq 320$.
\end{abstract}

\maketitle

\section{Introduction}

Let $\varphi$ denote Euler's totient function, and let $\sigma$ denote the sum-of-divisors function. If $p$ is a prime and $h$ is a positive integer such that $p+h$ is also prime, then
\begin{align*}
  \varphi(p+h) &= (p+h)-1=(p-1)+h=\varphi(p)+h,\\
  \sigma(p+h) &= (p+h)+1=(p+1)+h=\sigma(p)+h.
\end{align*}
More generally, we ask which positive integers $n$ and $h$ satisfy both \emph{jump conditions}
\begin{equation}\label{E:jump}
  \varphi(n+h)=\varphi(n)+h \qquad\text{and}\qquad \sigma(n+h)=\sigma(n)+h.
\end{equation}
Indeed, these jump conditions can also hold when $n$ and $n+h$ are composite. For instance,
\[
  \varphi(65+12)=60=\varphi(65)+12 \qquad\text{and}\qquad \sigma(65+12)=96=\sigma(65)+12.
\]

The composite integers $n$ satisfying \eqref{E:jump} with $h = 12$ form the sequence A056777 in the On-Line Encyclopedia of Integer Sequences (OEIS) \cite{OEIS}.  In the example above, the prime factors of $65=5\cdot 13$ and $77=7\cdot 11$ are $5,7,11,13$ in increasing order.  In an OEIS comment dated October 2000, McCranie conjectured that every term of the sequence has the form $n = p(p+8)$, where $p$, $p+2$, $p+6$, and $p+8$ are all prime.  In 2004, Stephan \cite[Equation 33]{stephan2004provedisprove} conjectured that every term $n$ of the sequence satisfies the following congruence (with a typographical error corrected):
\[ n \equiv 65 \pmod{72}. \]

Recently, Roy Choudhury and Wei \cite{choudhury2026primequadrupletsjumpconditions} noted that Stephan's conjecture would follow from McCranie's. Using a computer search, the same authors verified McCranie's conjecture for $n \leq 10^{12}$ and proved it when both $n$ and $n+12$ are squarefree semiprimes, that is, products of two distinct primes. McCranie's conjecture remains open in general.

Our first theorem settles McCranie's conjecture under the assumption that both $n$ and $n+12$ are squarefree, removing the semiprime assumption of \cite{choudhury2026primequadrupletsjumpconditions}. Moreover, it characterizes the squarefree composite solutions to \eqref{E:jump} for every positive jump $h$ not divisible by $8$.

\begin{theorem}\label{T:Quadruples}
Let $h$ be a positive integer such that $8\nmid h$. Suppose that $n$ and $n+h$ are squarefree composite positive integers. Then the jump conditions \eqref{E:jump} hold if and only if there exist integers $p,a,b$ with $a>b>0$ such that $p,p+a-b,p+a+b,p+2a$ are all prime and
\[
  n=p(p+2a) \quad\text{and}\quad n+h=(p+a-b)(p+a+b).
\]
In this case, $h=a^2-b^2$ and $h\geq 12$.
\end{theorem}

\begin{corollary}\label{C:4}
Let $n$ be a composite positive integer such that $n$ and $n+12$ are squarefree. Then the jump conditions \eqref{E:jump} hold for $h=12$ if and only if $n=p(p+8)$ for some $p$ such that $p,p+2,p+6$, and $p+8$ are all prime.
\end{corollary}

The Hardy--Littlewood prime $k$-tuple conjecture \cite{MR1555183} predicts that there are infinitely many such prime quadruplets, and hence infinitely many squarefree solutions to \eqref{E:jump} when $h=12$.

A related question asks how often either arithmetic function takes the same value at two nearby integers. Erd\H{o}s, Pomerance, and S\'ark\"ozy \cite[p.~253]{MR869681} gave an upper bound for the number of positive integers $n\leq x$ satisfying $\varphi(n)=\varphi(n+1)$ and observed that the same bound holds for $\sigma(n)=\sigma(n+1)$. Ford \cite{MR4387170} later used results on prime tuples to prove that, for each of the equations $\varphi(n)=\varphi(n+h)$ and $\sigma(n)=\sigma(n+h)$, there is a positive proportion of shifts $h$ for which the equation has infinitely many solutions $n$.

We next consider which jumps are possible when both $n$ and $n+h$ are products of three distinct primes. By Theorem~\ref{T:Quadruples}, such a jump must be a multiple of $8$. For example, the pair
\[
  n=7337=11\cdot 23\cdot 29, \qquad n+320=7657=13\cdot 19\cdot 31
\]
satisfies \eqref{E:jump} with $h=320$. Our second theorem describes all such pairs in terms of six primes and imposes further restrictions on the jumps $h$ for which such pairs exist.

\begin{theorem}\label{T:ThreePrimes}
Let $h$ be a positive integer, and suppose that $n$ and $n+h$ are each products of three distinct primes. Then the jump conditions \eqref{E:jump} hold if and only if there exist integers $p,b,c,d,e,f$ with $0<b<c<d<e<f$ satisfying 
\[ d+e=b+c+f 
\qquad \text{and} \qquad 
de=bc+bf+cf\]
such that $p,p+b,p+c,p+d,p+e,$ and $p+f$ are all prime and
\[
  n=p(p+d)(p+e) \quad\text{and}\quad n+h=(p+b)(p+c)(p+f).
\]
In this case, $h=bcf$, $32\mid h$, and $h\geq 320$.
\end{theorem}

\begin{corollary}\label{C:6}
Let $n$ be a positive integer such that $n$ and $n+320$ are each products of three distinct primes. Then the jump conditions \eqref{E:jump} hold for $h=320$ if and only if $n=p(p+12)(p+18)$ for some $p$ such that $p,p+2,p+8,p+12,p+18$, and $p+20$ are all prime.
\end{corollary}

The primes $p$ as in Corollary~4 are listed in OEIS sequence A383393. Its first term, $p=11$, gives the pair $(7337,7657)$ above. Observe that the two triples of prime factors in this example satisfy
\[
11+23+29 = 13+19+31
\qquad \text{and} \qquad
11^2+23^2+29^2 = 13^2+19^2+31^2.
\]
More generally, the two triples of primes in Corollary~4 satisfy
\begin{align*}
p+(p+12)+(p+18) &= (p+2)+(p+8)+(p+20), \\
p^2+(p+12)^2+(p+18)^2 &= (p+2)^2+(p+8)^2+(p+20)^2.
\end{align*}
This observation connects our results to the classical Prouhet--Tarry--Escott problem \cite{MR1279058}, which asks for two distinct multisets of integers of the same cardinality whose sums of like powers agree up to a given degree $k$. By Lemma~\ref{L:three_prime_sums}, the two triples of prime factors in any solution covered by Theorem~\ref{T:ThreePrimes} give a solution for $k=2$.

\subsection{AI disclosure.} The authors used ChatGPT (GPT-6.2, OpenAI) in a limited capacity to assist with copyediting and checking mathematical arguments. The authors take full responsibility for the content and correctness of the article.

\section{Jumps not divisible by 8} \label{S:Thm1}

The goal of this section is to prove Theorem \ref{T:Quadruples}. We first show that, when $8 \nmid h$, both integers in a squarefree composite solution must be odd semiprimes, and then parametrize these pairs. Throughout, $n$ and $h$ denote positive integers. Since $\varphi(m)$ is even for every $m>2$, the first jump condition forces $h$ to be even whenever $n$ and $n+h$ are composite. Thus $n$ and $n+h$ have the same parity in any such solution. 

\begin{lemma}\label{L:semiprime_pair}
Suppose that $n$ and $n+h$ are squarefree composite integers satisfying the jump
conditions \eqref{E:jump}. Then $n$ is a semiprime if and only if $n+h$ is a semiprime.
\end{lemma}
\begin{proof}
Suppose first that $n$ is a semiprime and $n+h$ has $k\geq3$ distinct prime factors. Write $n=pq$ and $n+h=\prod_{i=1}^{k}p_i$. By multiplicativity,
\[
\varphi(n)=(p-1)(q-1) 
\qquad \text{and} \qquad
\sigma(n)=(p+1)(q+1).
\]
With the convention that the empty product is $1$, we have
\begin{align*}
\varphi(n+h)&=\prod_{i=1}^{k}(p_i-1)=\sum_{j=0}^{k}(-1)^{k-j}\sum_{\substack{S\subseteq \{1,\ldots,k\}\\ \lvert S\rvert =j}}\prod_{i\in S}p_i, \\
\sigma(n+h)&=\prod_{i=1}^{k}(p_i+1)=\sum_{j=0}^{k}\sum_{\substack{S\subseteq \{1,\ldots,k\}\\ \lvert S\rvert =j}}\prod_{i\in S}p_i.
\end{align*}
Adding the expansions cancels the terms with $k-j$ odd, so
$$\varphi(n+h)+\sigma(n+h)=2\sum_{\substack{j=0 \\ j\equiv k \pmod{2}}}^{k}\sum_{\substack{S\subseteq \{1,\ldots,k\}\\ \lvert S\rvert =j}}\prod_{i\in S}p_i.$$ 
By the jump conditions, the left-hand side is $2pq+2+2h$. Dividing by $2$ and subtracting the term with $j = k$, which is $n+h=pq+h$, gives
$$1=\sum_{\substack{j=0 \\ j\equiv k \pmod{2}}}^{k-1}\sum_{\substack{S\subseteq \{1,\ldots,k\}\\ \lvert S\rvert =j}}\prod_{i\in S}p_i.$$ But the right-hand side is greater than $1$, since the sum contains the terms with $j=k-2 \geq 1$, each a nonempty product of primes. This is a contradiction.

For the converse, suppose that $n+h$ is a semiprime and $n$ has $k \geq 3$ distinct prime factors. Write $n=\prod_{i=1}^{k}p_i$ and $n+h=pq$. Then $\varphi(n+h)+\sigma(n+h) = 2pq+2$. Thus, by the jump conditions,
\[
\varphi(n)+\sigma(n)=2pq+2-2h=2n+2.
\]
Upon expanding the left-hand side as above, dividing by $2$, and subtracting $n$ from both sides, we obtain $1$ as the sum of the remaining terms. As before, the terms with $j = k-2$ imply that this sum is greater than $1$, a contradiction.
\end{proof}

\begin{lemma}\label{L:even_triples}
If $n$ and $n+h$ are both squarefree and even, and each has exactly three distinct prime factors, then $n$ and $n+h$ cannot satisfy the jump conditions \eqref{E:jump}.
\end{lemma}
\begin{proof}
Suppose that the jump conditions hold. Because $n$ and $n+h$ are even, we may write
$n=2p_2p_3$ and $n+h=2p'_2p'_3$, where the remaining prime factors are odd. By multiplicativity,
\begin{align*}
\varphi(n)&=p_2p_3-p_2-p_3+1,
& \sigma(n)&=3(p_2p_3+p_2+p_3+1),\\
\varphi(n+h)&=p'_2p'_3-p'_2-p'_3+1,
& \sigma(n+h)&=3(p'_2p'_3+p'_2+p'_3+1).
\end{align*}
Since $p'_2p'_3-p_2p_3=\frac{h}{2}$, the equation $\varphi(n+h)=\varphi(n)+h$ can be rewritten as \begin{equation} \label{Eq:phi_simplified}
    \frac{h}{2}-p'_2-p'_3=-p_2-p_3+h.
\end{equation}
Similarly, writing out $\sigma(n+h)=\sigma(n)+h$ and dividing by $3$ gives
\begin{equation} \label{Eq:sigma_simplified}
    \frac{h}{2}+p'_2+p'_3=p_2+p_3+\frac{h}{3}.
\end{equation}
Adding together  \eqref{Eq:phi_simplified} and  \eqref{Eq:sigma_simplified} gives $h=\frac{4h}{3}.$ Since $h > 0$, this is a contradiction.
\end{proof}

\begin{lemma}\label{L:odd_prime_factors}
Suppose that $n$ and $n+h$ are squarefree and satisfy the jump conditions
\eqref{E:jump}. If each has at least two odd prime factors and one has at least
three odd prime factors, then $8\mid h$.
\end{lemma}
\begin{proof}
Suppose that $8\nmid h$. The integers $n$ and $n+h$ have the same parity.
First suppose that $n+h$ has at least three odd prime factors.

If both integers are odd, write $n=p_1\cdots p_k$ and $n+h=p'_1\cdots p'_j$ with $k\geq 2$ and $j\geq 3.$ Then $8\mid \varphi(n+h)$ and $8\mid \sigma(n+h)$, since each product contains at least three even factors. By the jump conditions, it suffices to show that either $8\mid \varphi(n)$ or $8\mid \sigma(n)$. The products
\[
\varphi(n)=(p_1-1)\cdots(p_k-1)
\qquad \text{and} \qquad
\sigma(n)=(p_1+1)\cdots(p_k+1)
\]
each contain $k$ even factors. If $k \geq 3$, both are multiples of $8$, so we only need to consider the case $k=2$. If $8\nmid\varphi(n)$, we must have $4\nmid(p_1-1)$ and $4\nmid(p_2-1).$ Thus both primes are congruent to $3$ modulo $4$. This forces $4\mid(p_1+1)$ and $4\mid(p_2+1)$ and thus $8\mid\sigma(n).$ A similar argument shows that if  $8\nmid\sigma(n),$ then  $8\mid\varphi(n).$ In
either case, the corresponding jump condition gives $8 \mid h$, a contradiction. 

If both integers are even, write $n=2p_2\cdots p_k$ and $n+h=2p'_2\cdots p'_j$ with $k\geq 3$ and $j\geq 4.$ Again, $8\mid \varphi(n+h)$ and $8\mid \sigma(n+h).$ As in the odd case, it suffices to show that either $8\mid \varphi(n)$ or $8\mid \sigma(n)$. The products 
\[
\varphi(n)=(p_2-1)\cdots(p_k-1)
\qquad \text{and} \qquad
\sigma(n)=3(p_2+1)\cdots(p_k+1)
\]
each contain $k-1$ even factors. If $k\geq4$, both are divisible by $8$.
If $k=3$, then $\varphi(n)=(p_2-1)(p_3-1)$ and $\sigma(n)=3(p_2+1)(p_3+1).$ The same argument with $p_2,p_3$ shows that
at least one of $\varphi(n)$ and $\sigma(n)$ is divisible by $8$. As in the odd case, the
corresponding jump condition gives $8\mid h$, a contradiction.

If instead $n$ has at least three odd prime factors, the same argument
applies with $n$ and $n+h$ interchanged, since divisibility by $8$ is unaffected
by changing the sign of either difference.
\end{proof}

\begin{lemma} \label{L:Observation}
If $n$ and $n+h$ are both even squarefree semiprimes, then $n$ and $n+h$ cannot satisfy the jump conditions \eqref{E:jump}.
\end{lemma}
\begin{proof} Writing $n=2q$ and $n+h=2q'$ gives $\varphi(n)=q-1$ and $\varphi(n+h)=q'-1$. The first jump condition would give $q'-q=h$, whereas $q'-q=\frac{h}{2}$ by the factorizations of $n$ and $n+h$, contradicting that $h > 0$.
\end{proof}

\begin{proposition} \label{P:semiprime_parametrization}
If $n$ and $n+h$ are squarefree semiprimes, then the jump conditions \eqref{E:jump} hold if and only if there exist integers $p, a, b$ with $a > b > 0$ such that $ p, p+a-b, p+a+b, p+2a$ are all prime, $n=p(p+2a)$, and $n+h=(p+a-b)(p+a+b)$. In this case, $h=a^2-b^2.$
\end{proposition}
\begin{proof}
First suppose that the stated prime configuration holds. Subtracting the two factorizations gives
\[
    h=(p+a-b)(p+a+b)-p(p+2a)=a^2-b^2.
\]
Thus
\begin{align*}
\varphi(n)&=(p-1)(p+2a-1)=p^2+2ap-2p-2a+1, \\
\varphi(n+h)&=(p+a-b-1)(p+a+b-1)=p^2+2ap-2p-2a+1+a^2-b^2=\varphi(n)+h, \\
\sigma(n)&=(p+1)(p+2a+1)=p^2+2ap+2p+2a+1, \\
\sigma(n+h)&=(p+a-b+1)(p+a+b+1)=p^2+2ap+2p+2a+1+a^2-b^2=\sigma(n)+h.
\end{align*}
Hence
$$\varphi(n+h)-\varphi(n)=h \qquad \text{and} \qquad \sigma(n+h)-\sigma(n)=h.$$

Conversely, suppose that the jump conditions hold, and write $n=pq$ and $n+h=p'q'$ with $p,q,p',q'$ primes. Order the primes so that $p < q$ and $p' < q'$. Then 
\begin{align*}
    \varphi(n)&=(p-1)(q-1)=n-p-q+1, \\
    \varphi(n+h)&=(p'-1)(q'-1)=n+h-p'-q'+1, \\
    \sigma(n)&=(p+1)(q+1)=n+p+q+1, \\
    \sigma(n+h)&=n+h+p'+q'+1.
\end{align*}
Therefore, 
\begin{align*}
\varphi(n+h)-\varphi(n)&=(n+h-p'-q'+1)-(n-p-q+1)=h-(p'+q')+(p+q), \\
\sigma(n+h)-\sigma(n)&=(n+h+p'+q'+1)-(n+p+q+1)=h+(p'+q')-(p+q).
\end{align*}
Both differences equal $h$ if and only if
$$p+q=p'+q'.$$ 

We adapt the discriminant argument of Roy Choudhury and Wei
\cite[proof of Theorem 2.2]{choudhury2026primequadrupletsjumpconditions}. Let $S=p+q=p'+q'.$ Then $p,q$ are the roots of $X^2-SX+n=0,$ and $p',q'$ are the roots of $X^2-SX+(n+h)=0.$ Let $u = q-p >0$ and $v = q'-p' >0$. The discriminants satisfy $$u^2=S^2-4n=(q-p)^2 \qquad \text{and} \qquad v^2=S^2-4(n+h)=(q'-p')^2,$$ so $u^2-v^2=4h >0$ and $u > v$. We want integer pairs $(u,v)$ that satisfy $u^2-v^2=4h.$ Factoring gives $4h=(u-v)(u+v)$. The factors $u-v$ and $u+v$ have the same parity because their sum is $2u$. Since their product is even, both factors are even. Write $u-v=2\alpha$ and $u+v=2\beta$ with $0 < \alpha<\beta$ and $\alpha \beta =h.$ Each such factorization of $h$ gives a candidate pair $(u,v) = (\alpha+\beta,\beta-\alpha).$

The two integers $n$ and $n+h$ have the same parity, so Lemma \ref{L:Observation}  rules out the even case. Thus $n$ is odd, so $p$ and $q$ are odd, and $S$ is even. Since $S-2p=u$ and $S-2p'=v,$ $u=\alpha+\beta$ and $v=\beta-\alpha$ are both even. From $q-p=\alpha+\beta$ we get that $q=p+\alpha+\beta.$ This gives the system of equations
\[
p'+q'=2p+\alpha+\beta
\qquad \text{and} \qquad
q'-p'=\beta-\alpha.
\]
Solving gives $p'=p+\alpha$ and $q'=p+\beta$. In particular, $\alpha$ and $\beta$ are even, since all four primes are odd. Let $a=\frac{u}{2}$ and $b=\frac{v}{2}.$ Since $u$ and $v$ are even and $u > v > 0$, $a$ and $b$ are integers with $a>b>0$. Then $\alpha=a-b$ and $\beta=a+b$, so $h=\alpha\beta=a^2-b^2$. Hence
$$(p,p',q',q)=(p,p+\alpha,p+\beta,p+\alpha+\beta)=(p,p+a-b,p+a+b,p+2a),$$ completing the proof.
\end{proof}

\begin{proof}[Proof of Theorem~\ref{T:Quadruples}]
Suppose that $8\nmid h$ and that the squarefree composite integers $n$ and $n+h$
satisfy \eqref{E:jump}. They have the same parity. By Lemma~\ref{L:semiprime_pair},
either both are semiprimes or each has at least three prime factors. In the latter
case, if both are odd, Lemma~\ref{L:odd_prime_factors} gives $8\mid h$, a
contradiction. If both are even, each has at least two odd prime factors. The
same lemma shows that neither can have three or more odd prime factors. Thus
each has exactly three prime factors in all, which Lemma~\ref{L:even_triples}
rules out. Consequently both integers are semiprimes, and Lemma \ref{L:Observation} implies that they are odd.

Proposition~\ref{P:semiprime_parametrization} now gives the asserted prime configuration and its converse, with $h=(a-b)(a+b)$. The distinct positive integers $a-b$ and $a+b$ are differences of odd primes, so both are even. Since $8\nmid h$, both are congruent to $2$ modulo $4$. Thus $a-b\geq 2$, $a+b\geq 6$, and $h\geq 12$. The example with $n = 65$ and $h = 12$ in the introduction attains this bound. 
\end{proof}

\begin{proof}[Proof of Corollary \ref{C:4}.]
If a composite $n$ satisfies \eqref{E:jump} with $h=12$, then $n+12$ is also
composite, since
\[
\sigma(n+12)-(n+12)=\sigma(n)-n>1.
\]
Thus Theorem~\ref{T:Quadruples} applies.
For $h = 12$, the prime configuration in Theorem \ref{T:Quadruples} reduces to quadruplets of the form $p$, $p+2$, $p+6$, $p+8$, as follows. Indeed, $a-b$ and $a+b$ are positive integers of the same parity whose product is $12$, so both are even. Since $a-b < a+b$, the two factors must be $2$ and $6$, respectively. Hence $a=4$ and $b=2$, so $n=p(p+8)$.

Conversely, if $n=p(p+8)$ and the four indicated numbers are prime,
then $n+12=(p+2)(p+6)$, so Theorem~\ref{T:Quadruples} gives \eqref{E:jump}.
\end{proof}

\section{Products of three distinct primes} \label{S:Thm2}

The goal of this section is to prove Theorem~\ref{T:ThreePrimes}. We first express the jump conditions in terms of the prime factors and then parametrize these pairs. We conclude by proving the divisibility condition and lower bound for $h$. Throughout, $n$ and $h$ denote positive integers.

\begin{lemma} \label{L:three_prime_sums}
Suppose that $n=pqr$ and $n+h=stu$ are each products of three distinct primes. Then the jump conditions \eqref{E:jump} hold if and only if
\begin{equation} \label{E:sumdiff}
p+q+r=s+t+u
\qquad \text{and} \qquad
pq+pr+qr=st+su+tu.
\end{equation}
\end{lemma}
\begin{proof}
By multiplicativity,
\begin{align*}
\varphi(n)&=pqr-pq-pr-qr+p+q+r-1, \\
\varphi(n+h)&=stu-st-su-tu+s+t+u-1, \\
\sigma(n)&=pqr+pq+pr+qr+p+q+r+1, \\
\sigma(n+h)&=stu+st+su+tu+s+t+u+1.
\end{align*}
Since $stu-pqr=h$, the jump conditions are equivalent to
\begin{align*}
-st-su-tu+s+t+u&=-pq-pr-qr+p+q+r, \\
st+su+tu+s+t+u&=pq+pr+qr+p+q+r.
\end{align*}
Adding and subtracting these equations shows that they are equivalent to \eqref{E:sumdiff}.
\end{proof}

\begin{proposition} \label{P:three_prime_parametrization}
If $n$ and $n+h$ are each products of three distinct primes, then the jump conditions \eqref{E:jump} hold if and only if there exist integers $p,b,c,d,e,f$ with $0<b<c<d<e<f$ satisfying $d+e=b+c+f$ and $de=bc+bf+cf$ such that $p,p+b,p+c,p+d,p+e,p+f$ are all prime and
\[
n=p(p+d)(p+e) \qquad \text{and} \qquad n+h=(p+b)(p+c)(p+f).
\]
In this case, $h=bcf$, and $b,c,d,e,f$ are even.
\end{proposition}
\begin{proof}
First suppose that the stated prime configuration holds. Subtracting the two factorizations gives
\begin{align*}
h&=(p+b)(p+c)(p+f)-p(p+d)(p+e)\\
&=(b+c+f-d-e)p^2+(bc+bf+cf-de)p+bcf\\
&=bcf.
\end{align*}
The sums of the prime factors are $3p+d+e$ and $3p+b+c+f$, and the sums of their pairwise products are
\[
3p^2+2(d+e)p+de \qquad \text{and} \qquad 3p^2+2(b+c+f)p+bc+bf+cf,
\]
respectively. These agree by hypothesis, so Lemma~\ref{L:three_prime_sums} gives the jump conditions.

Conversely, suppose that $n=pqr$ and $n+h=stu$ are products of three distinct primes satisfying the jump conditions \eqref{E:jump}. By Lemma~\ref{L:three_prime_sums}, the equalities \eqref{E:sumdiff} hold. Assume $p<q<r$ and $s<t<u$. If $p=s$, then \eqref{E:sumdiff} gives $q+r=t+u$ and $qr=tu$. Thus $n=n+h$, contrary to $h>0$. There are two remaining possibilities: $p<s$ or $p>s$. We consider these cases in turn.

(\emph{Case 1}) Assume that $p>s$, and write $p=s+\alpha$, $q=s+\beta$, $r=s+\gamma$, $t=s+\delta$, and $u=s+\epsilon$, where $0<\alpha<\beta<\gamma$ and $0<\delta<\epsilon$. Expanding $n=pqr$ and $n+h=stu$,
\begin{align*}
n&=s^3+(\alpha+\beta+\gamma)s^2+(\alpha\beta+\alpha\gamma+\beta\gamma)s+\alpha\beta\gamma, \\
n+h&=s(s+\delta)(s+\epsilon)=s^3+(\delta+\epsilon)s^2+(\delta\epsilon)s.
\end{align*}
Rewriting \eqref{E:sumdiff},
\[
\alpha+\beta+\gamma=\delta+\epsilon \qquad \text{and} \qquad \alpha\beta+\alpha\gamma+\beta\gamma=\delta\epsilon.
\]
Now subtracting $n$ from $n+h$ gives $h=-\alpha\beta\gamma$, which is necessarily negative. This contradicts that $h>0$, so this case is impossible.

(\emph{Case 2}) Assume that $p<s$, and write $q=p+\alpha$, $r=p+\beta$, $s=p+\gamma$, $t=p+\delta$, and $u=p+\epsilon$, where $0<\alpha<\beta$ and $0<\gamma<\delta<\epsilon$. Expanding $n=pqr$ and $n+h=stu$,
\begin{align*}
n&=p^3+(\alpha+\beta)p^2+(\alpha\beta)p, \\
n+h&=p^3+(\gamma+\delta+\epsilon)p^2+(\gamma\delta+\gamma\epsilon+\delta\epsilon)p+\gamma\delta\epsilon.
\end{align*}
As in Case 1,
\[
\alpha+\beta=\gamma+\delta+\epsilon \qquad \text{and} \qquad \alpha\beta=\gamma\delta+\gamma\epsilon+\delta\epsilon.
\]
Subtracting $n$ from $n+h$ gives
\[
h=\gamma\delta\epsilon.
\]

We now show that $0<\gamma<\delta<\alpha<\beta<\epsilon$. If $\delta\geq\beta$, then $\alpha+\beta < 2 \beta \leq 2 \delta <\gamma+\delta+\epsilon$, contradicting their equality. Thus $\delta<\beta$. If $\beta\geq\epsilon$, then
\[
(\beta-\gamma)(\beta-\delta)(\beta-\epsilon)\geq0.
\]
On the other hand, expanding and using the two identities above gives
\[
(\beta-\gamma)(\beta-\delta)(\beta-\epsilon)=-\gamma\delta\epsilon<0,
\]
a contradiction. Thus $\beta<\epsilon$. Moreover,
\[
(\alpha-\delta)(\beta-\delta)=\alpha\beta-\delta(\alpha+\beta)+\delta^2=\gamma\epsilon>0.
\]
Since $\beta-\delta>0$, we have $\delta<\alpha$. Therefore
\[
0<\gamma<\delta<\alpha<\beta<\epsilon.
\]
Taking
\[
(b,c,d,e,f)=(\gamma,\delta,\alpha,\beta,\epsilon)
\]
gives the required ordering, relations, and prime factorizations, with $h=bcf$.

Finally, the integers $n$ and $n+h$ have the same parity by the first jump condition, and Lemma~\ref{L:even_triples} rules out the even case. Thus all six primes are odd, and $b,c,d,e,f$ are even.
\end{proof}

\begin{lemma} \label{L:three_prime_divisibility}
If $b,c,d,e,f$ are even integers satisfying $d+e=b+c+f$ and $de=bc+bf+cf$, then $32\mid bcf$.
\end{lemma}
\begin{proof}
Using the two relations, we have
\[
d^2+e^2=(d+e)^2-2de=b^2+c^2+f^2.
\]
Every even square is congruent to $0$, $4$, or $16$ modulo $32$, so the left-hand side is congruent to one of $0,4,8,16,20$. If $32\nmid bcf$, then none of $b,c,f$ is divisible by $8$, and at most one is divisible by $4$. Thus either $b,c,f$ are all congruent to $2$ modulo $4$, or exactly one is congruent to $4$ modulo $8$ and the other two are congruent to $2$ modulo $4$. The right-hand side is then congruent to $12$ or $24$ modulo $32$, respectively, a contradiction. Hence $32\mid bcf$.
\end{proof}

\begin{lemma} \label{L:three_prime_lower_bound}
Suppose that $b,c,d,e,f$ are even integers satisfying $0<b<c<d<e<f$, $d+e=b+c+f$, and $de=bc+bf+cf$. If $p,p+b,p+c,p+d,p+e,p+f$ are all prime for some integer $p$, then $bc\geq16$ and $f\geq20$. In particular, $bcf\geq320$.
\end{lemma}
\begin{proof}
Let $x=f-e$ and $y=f-d$. Then $x$ and $y$ are positive even integers with $x<y$, and
\[
xy=f^2-f(d+e)+de=bc, \qquad f=b+c+x+y.
\]
If $bc<16$, then $(b,c)$ is either $(2,4)$ or $(2,6)$. Since $xy=bc$ and $x,y$ are positive even integers with $x<y$, $(x,y)=(b,c)$ in each case. Using $d=f-y=b+c+x$ and $e=f-x=b+c+y$, we obtain the six offsets
\[
(0,2,4,8,10,12) \qquad\text{or}\qquad (0,2,6,10,14,16).
\]
Each list contains two representatives of every residue class modulo $3$. Thus two of the six indicated primes would be distinct multiples of $3$, a contradiction. Hence $bc\geq16$.

The arithmetic--geometric mean inequality now gives
\[
b+c>2\sqrt{bc}\geq8 \qquad\text{and}\qquad x+y>2\sqrt{xy}\geq8,
\]
where the strict inequalities follow from $b<c$ and $x<y$. Both sums are even, so each is at least $10$. Thus $f\geq20$ and $bcf\geq320$.
\end{proof}

\begin{proof}[Proof of Theorem~\ref{T:ThreePrimes}]
Proposition~\ref{P:three_prime_parametrization} gives the asserted prime configuration and its converse, with $h=bcf$ and $b,c,d,e,f$ even. Lemma~\ref{L:three_prime_divisibility} gives $32\mid h$, and Lemma~\ref{L:three_prime_lower_bound} gives $h\geq320$. The example with $n=7337$ and $h=320$ in the introduction attains this bound.
\end{proof}

\begin{proof}[Proof of Corollary \ref{C:6}]
Suppose that $n$ satisfies \eqref{E:jump} with $h=320$.
The prime configuration in Theorem~\ref{T:ThreePrimes} reduces to
sextuples of the form $p$, $p+2$, $p+8$, $p+12$, $p+18$, $p+20$,
as follows. Indeed, Lemma \ref{L:three_prime_lower_bound} gives $bc\geq16$ and $f\geq20$. Since $bcf=320$, we must have $bc=16$
and $f=20$. Since $b$ and $c$ are positive even integers such that $b < c$, the two factors
must be $2$ and $8$, respectively. Hence $d+e=30$ and $de=216$,
so $d=12$ and $e=18$. Thus $n=p(p+12)(p+18)$.

Conversely, if $n=p(p+12)(p+18)$ and the six indicated numbers
are prime, then $n+320=(p+2)(p+8)(p+20)$, so
Theorem~\ref{T:ThreePrimes} gives \eqref{E:jump}.
\end{proof}

\bibliographystyle{amsplain}
\bibliography{references}

@misc{choudhury2026primequadrupletsjumpconditions,
     AUTHOR = {Roy Choudhury, Himaghna and Wei, Shicheng},
      TITLE = {Prime quadruplets and jump conditions on arithmetic functions},
       YEAR = {2026},
       NOTE = {arXiv:2606.10331},
        URL = {https://arxiv.org/abs/2606.10331},
}

@misc{stephan2004provedisprove,
    AUTHOR = {Stephan, Ralf},
     TITLE = {Prove or Disprove. 100 Conjectures from the {OEIS}},
      YEAR = {2004},
      NOTE = {arXiv:math/0409509},
       URL = {https\://arxiv.org/abs/math/0409509},
}

@misc {OEIS,
     AUTHOR = {{OEIS Foundation Inc.}},
      TITLE = {{The On-Line Encyclopedia of Integer Sequences}},
       YEAR = {2026},
HOWPUBLISHED = {\url{https://oeis.org/}},
       NOTE = {Accessed November 2026.},
}

@article {MR1555183,
    AUTHOR = {Hardy, G. H. and Littlewood, J. E.},
     TITLE = {Some problems of `{P}artitio numerorum'; {III}: {O}n the
              expression of a number as a sum of primes},
   JOURNAL = {Acta Math.},
  FJOURNAL = {Acta Mathematica},
    VOLUME = {44},
      YEAR = {1923},
    NUMBER = {1},
     PAGES = {1--70},
      ISSN = {0001-5962,1871-2509},
   MRCLASS = {DML},
  MRNUMBER = {1555183},
       DOI = {10.1007/BF02403921},
       URL = {https://doi.org/10.1007/BF02403921},
}

@article {MR869681,
    AUTHOR = {Erd\H{o}s, P. and Pomerance, C. and S\'{a}rk\"{o}zy, A.},
     TITLE = {On locally repeated values of certain arithmetic functions.
              {II}},
   JOURNAL = {Acta Math. Hungar.},
  FJOURNAL = {Acta Mathematica Hungarica},
    VOLUME = {49},
      YEAR = {1987},
    NUMBER = {1-2},
     PAGES = {251--259},
      ISSN = {0236-5294,1588-2632},
   MRCLASS = {11A25 (11N25 11N37)},
  MRNUMBER = {869681},
MRREVIEWER = {Jean-Marie\ De Koninck},
       DOI = {10.1007/BF01956329},
       URL = {https://doi.org/10.1007/BF01956329},
}

@article {MR4387170,
    AUTHOR = {Ford, Kevin},
     TITLE = {Solutions of {$\phi(n)=\phi(n+k)$} and
              {$\sigma(n)=\sigma(n+k)$}},
   JOURNAL = {Int. Math. Res. Not. IMRN},
  FJOURNAL = {International Mathematics Research Notices. IMRN},
      YEAR = {2022},
    NUMBER = {5},
     PAGES = {3561--3570},
      ISSN = {1073-7928,1687-0247},
   MRCLASS = {11A25 (39A99)},
  MRNUMBER = {4387170},
MRREVIEWER = {Davi\ Lima},
       DOI = {10.1093/imrn/rnaa218},
       URL = {https://doi.org/10.1093/imrn/rnaa218},
}

@article {MR1279058,
    AUTHOR = {Borwein, Peter and Ingalls, Colin},
     TITLE = {The {P}rouhet-{T}arry-{E}scott problem revisited},
   JOURNAL = {Enseign. Math. (2)},
  FJOURNAL = {L'Enseignement Math\'{e}matique. Revue Internationale. 2e
              S\'{e}rie},
    VOLUME = {40},
      YEAR = {1994},
    NUMBER = {1-2},
     PAGES = {3--27},
      ISSN = {0013-8584},
   MRCLASS = {11D72 (11P05)},
  MRNUMBER = {1279058},
MRREVIEWER = {Ekkehard\ Kr\"{a}tzel},
}

\end{document}